\documentclass[reqno,12pt, a4paper]{amsart}

\usepackage{epsf}
\usepackage{graphics}
\usepackage{graphicx}
\usepackage{amssymb}
\usepackage{amsmath}
\usepackage{hyperref}
\usepackage{enumitem}
\usepackage{mismath}

\date{}

\theoremstyle{plain}
\newtheorem{thm}{Theorem}

\newtheorem{prop}[thm]{Proposition}
\newtheorem{lem}[thm]{Lemma}
\newtheorem{rem}[thm]{Remark}

\newtheorem*{rem*}{Remark}
\newenvironment{Rem*}{\begin{rem*}\rm}{\end{rem*}}

\theoremstyle{definition}

\theoremstyle{remark}

\def\N{{\mathbb N}}
\def\Z{{\mathbb Z}}

\def\R{{\mathbb R}}
\def\H{{\mathbb H}}

\newcommand{\Sys}[1]{\mathfrak{S}(#1)}
\newcommand{\sys}[1]{\operatorname{sys}(#1)}
\newcommand{\kiss}[1]{\operatorname{Kiss}(#1)}

\newcommand{\moduli}{\mathcal{M}_{g,n}}
\newcommand{\rmodulitorus}{\mathcal{RM}_{1,n}}
\newcommand{\modulitorus}{\mathcal{M}_{1,n}}
\newcommand{\dist}[2]{\operatorname{dist}(#1,#2)}

\graphicspath{{Figures/}}

\title{The kissing number of punctured tori}
\author{Jasmin Jörg}
\address{Mathematisches Institut, Universität Bern, Switzerland}
\email{jasmin.joerg@unibe.ch}
\date{}

\begin{document}

\begin{abstract} 
We prove that the kissing number of hyperbolic $n$-punctured tori is at most $4n+118$. For even $n\geq16$, we provide examples of hyperbolic $n$-punctured tori with $\frac{7}{2}n$ systoles. In the last part of this article, we consider the more general setting of $n$-punctured tori with a complete, finite area Riemannian metric of variable curvature and show that their maximal kissing number is between $4n$ and $6n$.
\end{abstract}

\maketitle

\section{Introduction}

We denote by $\mathcal{M}_{g,n}$ the \emph{moduli space} of hyperbolic surfaces of signature $(g,n)$, the space of all complete, finite area hyperbolic surfaces of genus $g$ with $n$ cusps, up to isometry. Let $S\in \moduli $. We call a simple closed curve on $S$ \emph{essential}, if it is non-contractible and not homotopic to a puncture. Among all essential curves on $S$ there exists a shortest, we call its length the \emph{systole of $S$}:
\[ \sys{S} = \min\{\ell(\gamma) \mid \text{$\gamma$ is an essential closed curve on $S$}\}.\]
Any essential curve $\gamma$ on $S$ with $\ell(\gamma)=\sys{S}$ is called a \emph{systole}. We denote by $\Sys{S}$ the set of all systoles on $S$ and by $\kiss{S}=|\Sys{S}|$ its \emph{kissing number}. 

A given surface $S \in \moduli$ may have multiple systoles, but not infinitely many. We are interested in the maximum of $\kiss{S}$ over all $S\in \moduli$. 
Exact answers to this question are known only in a handful of cases. For closed hyperbolic surfaces, the only known case is genus 2, where the maximum is uniquely realised by the Bolza surface with its 12 systoles \cite[Theorem 5]{schmutz1994systoles}. For surfaces with punctures, it is known that the maximal kissing number of a 4-punctured sphere and a once-punctured torus is 3, and the one of the 2-punctured torus is 5 \cite[Theorem 4]{schmutz1994systoles}.

The best known upper bound for the maximal kissing number is due to Fanoni and Parlier \cite{Fanoni_2015}. They prove that there exists a universal constant $C$ such that for any $S \in \moduli$ with $g\geq 1$ it holds that
\[ \kiss{S} \leq C(g+n) \frac{g}{\log(g+1)}.\]
In particular, this means that for fixed $g$, the maximal kissing number grows at most linearly in $n$.

Congruence surfaces $C(N)$, quotients of $\H$ by congruence subgroups $\Gamma(N)$ of $\text{PSL}(2,\Z)$, provide the best known lower bound for the maximal kissing number in their moduli space. These surfaces have genus $g_N\sim N^3$ and $n_N\sim N^2$ cusps. Schmutz Schaller proved that $C(N)$ has kissing number at least $g_N^{\frac{4}{3}-\varepsilon}$ for any $\varepsilon>0$ \cite{schaller1997extremal}. He conjectures that the maximal kissing number is of order $g^\frac{4}{3}$.

In this article, we want to focus on $n$-punctured tori. The bound given by Fanoni and Parlier indicates that the maximal kissing number grows at most linearly in the number of punctures. This establishes the linear growths of the maximal kissing number, as it is not hard to come up with examples of hyperbolic $n$-punctured tori whose kissing number grows linearly in $n$. However, the constant $C$ in the upper bound is of order $10^4$, so for any fixed $n$ the gap between the bounds remains very large. There is one immediate way to improve the upper bound in the case of punctured tori. Following Fanoni and Parlier we distinguish two types of systoles: Those that bound two cusps, and those that do not. A Euler characteristic argument proves that among the fist type, there can be at most $3n$ systoles. We further know that the systoles of the second type form a 1-system, i.e. any two of them intersect at most once \cite{Fanoni_2015}. The maximal size of a 1-system on a punctured torus is known to be $3n$ \cite{Malestein_2013}. Combining these two bounds yields an upper bound of $6n$ for the maximal kissing number. The main goal of this article is to further narrow the gap between the bounds.

\begin{thm} \label{thm:kiss}
    For $n \geq 1$, any n-punctured torus $T_n \in \modulitorus$ satisfies
    \[ \kiss{T_n}\leq 4n + 118.\]
    For even $n\geq 16$, it holds that
    \[\max \{ \kiss{T_n} \mid T_n \in \modulitorus \} \geq \frac{7}{2} n.\]
\end{thm}

It turns out that the upper bound $6n$ still holds when dropping the assumptions of constant curvature. Let $\rmodulitorus$ denote the space of $n$-punctured tori, endowed with a complete, finite area Riemannian metric, up to isometry, without any restriction on the curvature. In this setting, a homotopy class of a closed curve may contain multiple, possibly infinitely many, geodesics. Instead of counting systoles, we therefore count homotopy classes of systoles:
\[ \kiss{S} = |\Sys{S} / \sim | ,\]
where $\sim$ denotes free homotopy of curves. The following bounds hold for the maximal kissing number.
\pagebreak

\begin{thm}\label{thm:rkiss}
    For all $n \geq 8$:
    \[4n \leq \max\{\kiss{T_n} \mid T_n\in \rmodulitorus\} \leq 6n.\]
    Moreover, for $n=7$,
    \[\max\{\kiss{T} \mid T\in \mathcal{RM}_{1,7}\} = 42. \]
\end{thm}

This article is organized as follows: The second and third sections concern the proof of Theorem~\ref{thm:kiss}. The upper bound is given in Section~\ref{section:upper}. The key ingredient is a bound on the size of 1-systems consisting of systoles. In Section~\ref{section:lower}, we give a construction of hyperbolic $n$-punctured tori, for even $n\geq 16$, with $\frac{7}{2}n$ systoles. Finally, Section~\ref{section:variable} considers the variable curvature setting and proves Theorem~\ref{thm:rkiss}.

\section{Upper bound of Theorem~\ref{thm:kiss}} \label{section:upper}

For the upper bound given in Theorem~\ref{thm:kiss}, we make use of the intersection properties of systoles on punctured hyperbolic surfaces given in \cite{Fanoni_2015}. We briefly recall. For a surface $S\in \moduli$,

\begin{enumerate}
    \item any two systoles on $S$ intersect at most twice; \label{in}
    \item if two systoles on $S$ intersect twice, then one of them bounds two cusps. \label{cu}
\end{enumerate}

We distinguish two types of systoles: those that bound two cusps and those that do not. Let $A(S)$ denote the set of systoles on $S$ that bound two cusps.  An Euler characteristic argument shows that $|A(S)| \leq 6g-6+3n$, see \cite[Remark~4.3]{Fanoni_2015}.
In the particular case of the n-punctured torus, we have
\[|A(T_n)| \leq 3n.\]
By the above intersection properties, it follows that $\Sys{S} \setminus A(S)$ is a 1-system, i.e.\ any two curves intersect at most once. The upper bound in Theorem~\ref{thm:kiss} is the result of studying 1-systems consisting of systoles. For this we need the following two lemmas.

\begin{lem}\label{lem:59}
    Let $T_n\in \modulitorus$, $\alpha \in \Sys{T_n}$ be a systole on $T_n$ and $\Gamma \subset \Sys{T_n}$ be a collection of pairwise disjoint systoles such that $i(\alpha, \gamma) \neq 0$ for all $\gamma \in \Gamma$. Then $|\Gamma| \leq 59$.
\end{lem}
\begin{proof}
    We use two essential ingredients: An upper bound on the systole length and the Collar Lemma. Theorem~14 in \cite{schmutz1994congruence} gives, for $n\geq 2$, an upper bound for the systole length, which for $T_n$ is independent of $n$:
    \[\sys{T_n} \leq 4 \arcosh(3).\]
     Note that for small $n$ the statement of the lemma is trivial, so we may assume that $n\geq2$. 
     By the Collar Lemma (see \cite[Theorem 4.4.6]{buser1992}), the collars $\mathcal{C}(\gamma) = \{p \in T_n \mid \dist{p}{\gamma} \leq w(\gamma)\}$ around $\gamma \in \Gamma$ of width $w(\gamma)=\arsinh\left(1/\sinh\left(\frac{\ell(\gamma)}{2} \right) \right)$ are pairwise disjoint. Since $\alpha$ intersects all $\gamma \in \Gamma$, this means that the length of $\alpha$ is bounded below by the sum of collar widths of curves in $\Gamma$. Combined with the bound on the systole length this implies:
    \begin{align*}
        4 \arcosh(3) &\geq \sys{T_n} = \ell(\alpha) \\
        & \geq \sum_{\gamma \in \Gamma} 2w(\gamma) = 2|\Gamma| w(\sys{T_n}) \\
        &= 2|\Gamma|\arsinh\left(1/\sinh\left(\frac{\sys{T_n}}{2} \right)\right) \\
        & \geq 2|\Gamma|\arsinh\left(1/\sinh\left(2\arcosh(3)\right) \right).
    \end{align*}
    Rearranging proves the lemma:
    \[|\Gamma| \leq  \frac{2 \arcosh(3)}{\arsinh\left(1/\sinh\left(2\arcosh(3)\right) \right)} < 60.\]
\end{proof}

\begin{lem}\label{lem:1-sys}
    Let $\Gamma \subset \Sys{T_n}$ be a 1-system. Then $|\Gamma| \leq n+118$.
\end{lem}
\begin{proof}
    We start by decomposing $\Gamma$ into disjoint subsets: Denote by $T$ the (topological) torus obtained from $T_n$ by filling in the punctures. On $T$, $\Gamma$ is still a 1-system, but curves may now be homotopic and could be contractible. A 1-system on a torus consists of at most three non-trivial curves. Therefore there exist three curves $\gamma_1, \gamma_2, \gamma_3$ on $T$ such that each curve of $\Gamma$, viewed as a curve on $T$, is either homotopic to one of $\gamma_1, \gamma_2, \gamma_3$, or is contractible. We define for $i=1,2,3$:
    \begin{align*}
        \Gamma_i &= \{\gamma \in \Gamma \mid \gamma \text{ is homotopic to } \gamma_i \text{ in } T\}, \\
        \Gamma_0 &= \{\gamma \in \Gamma \mid \gamma \text{ is contractible in } T \}.
    \end{align*}
    This decomposes $\Gamma$ into four disjoint, possibly empty, sets: 
    \[\Gamma = \Gamma_0 \dot\cup \Gamma_1 \dot\cup \Gamma_2 \dot\cup \Gamma_3.\]
    We make two observations about the pairwise intersection of these curves:
    \begin{itemize}
        \item Any curve in $\Gamma_0$ bounds a punctured disk in $T_n$ and is therefore separating. This means that curves in $\Gamma_0$ must be disjoint from all other curves in $\Gamma$: Indeed, intersection numbers with separating curves are even, but at the same time $\Gamma$ is a 1-system.
        \item Any pair of non-trivial curves on the torus $T$ necessarily intersect. This means that $\gamma_1, \gamma_2, \gamma_3$ pairwise intersect exactly once. Since $\Gamma$ is a 1-system, it follows that also for all $\alpha \in \Gamma_i$ and $\beta \in  \Gamma_j$ for $i, j = 1,2,3$ and $i\neq j$ the intersection number is $i(\alpha, \beta)=1$.
    \end{itemize}

    The lemma now follows by considering two cases. In the first case, assume that at least two of $\Gamma_1, \Gamma_2, \Gamma_3$ are non-empty. W.l.o.g.\ let us assume $\Gamma_1, \Gamma_2 \neq \emptyset$. The second observation shows that we may apply Lemma~\ref{lem:59} which implies that $|\Gamma_1|, |\Gamma_2|\leq 59$. By the first observation, we know that the curves in $\Gamma_0\cup\Gamma_3$ are pairwise disjoint. Since $\chi(T_n)=n$, there can be at most $n$ pairwise disjoint simple closed curves on $T_n$, so $|\Gamma_0\cup\Gamma_3| \leq n$. Combined this means
    \[|\Gamma| = |\Gamma_0 \cup \Gamma_3| + |\Gamma_1| + |\Gamma_2| \leq n + 118.\]
    In the second case, at least two of $\Gamma_1, \Gamma_2, \Gamma_3$ are empty. W.l.o.g.\ assume $\Gamma_1, \Gamma_2 = \emptyset$. As before, from the first observation we know that the curves in $\Gamma = \Gamma_0 \cup \Gamma_3$ are pairwise disjoint and therefore $|\Gamma| \leq n$.
\end{proof}

The upper bound in Theorem~\ref{thm:kiss} is now a straightforward consequence: As mentioned at the beginning of this section, we decompose $\Sys{T_n}$ into two disjoint sets, $A(T_n)$ and $ \Sys{T_n} \setminus A(T_n)$. We already know that $|A(T_n)| \leq 3n $ and that $\Sys{T_n} \setminus A(T_n)$ is a 1-system. Lemma~\ref{lem:1-sys} applied to $\Sys{T_n} \setminus A(T_n)$ now yields $|\Sys{T_n} \setminus A(T_n)| \leq n+118$. The combination of the two prove:
    \[\kiss{T_n} \leq 4n+118.\]

\section{Lower bound of Theorem~\ref{thm:kiss}} \label{section:lower}

In this section, we construct hyperbolic $n$-punctured tori $T_n$ with $ \frac{7}{2}n$ systoles. This provides the lower bound in Theorem~\ref{thm:kiss}. The construction is a hyperbolic version of the (non-hyperbolic) construction of punctured spheres maximizing the kissing number given in \cite{baader2025}.

We start by constructing a hyperbolic plane $X$ with countably many cusps. To do this, consider a tiling of $\R^2$ by equilateral triangles, i.e.\ consider the hexagonal lattice in $\R^2$, spanned by vectors $e_1$ and $\frac{1}{2}e_1+\frac{\sqrt3}{2}e_2$. We replace each triangle with an ideal hyperbolic triangle, by glueing them \emph{without shear}. This means that the incircles of adjacent triangles are tangent. 

There is an isometry $T:X\to X$ on this punctured plane, given by a translation that maps each triangle on the triangle four rows above. More precisely, in terms of the hexagonal lattice in $\R^2$, $T$ is induced by the translation by the vector $2\sqrt{3}e_2$. The quotient surface $Z=X/T$, is an infinite hyperbolic cylinder with four rows of punctures. 

In a surface obtained by glueing ideal triangles without shear, there is a particularly simple way to compute the length of a curve, for details, see \cite{Petri_2017, Brooks2004}. We describe a curve $\gamma$ in terms of a word in the letters $L$ and $R$, by tracing $\gamma$ and recording in each triangle whether $\gamma$ turns left ($L$) or right ($R$). By replacing the letters $L$ and $R$ by matrices
\begin{align*}
   & L= \begin{pmatrix}
    1 & 1 \\
    0 & 1 
    \end{pmatrix}
&
     R= \begin{pmatrix}
    1 & 0 \\
    1 & 1 
    \end{pmatrix},
\end{align*}
we obtain a matrix $C$ associated to $\gamma$. We have the following relationship between the length of $\gamma$ and the trace of $C$:

\begin{align*}
    \ell(\gamma)=2\arcosh\left(\frac{\tr{C}}{2}\right).
\end{align*} 

\begin{figure}[ht]
    \centering
    \includegraphics[width=0.7\linewidth]{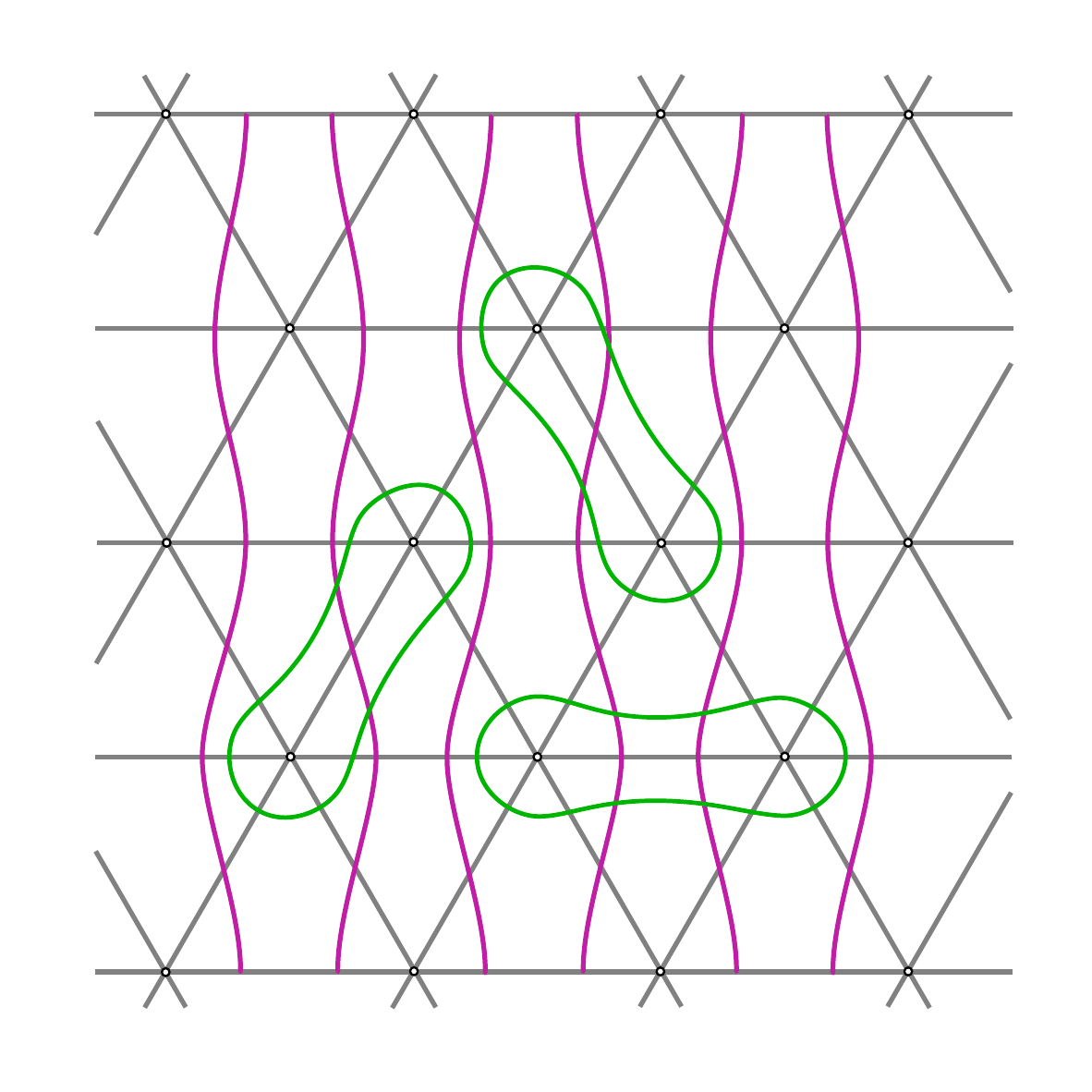}
    \caption{The curves $\alpha$ (purple) and $\beta$ (green)}
    \label{fig:plane}
\end{figure}

Now we consider two types of simple closed curves on $Z$, see Figure~\ref{fig:plane} for an image of the curves lifted to $X$. First, let $\alpha$ be a meridian of $Z$. More precisely, the isometry $T$ fixes the geodesics homotopic to vertical lines. These infinite geodesics descend to simple closed geodesics on $Z$, the meridians. The word corresponding to $\alpha$ is $L^2R^2L^2R^2$, and so the trace of the product $A$ is $\tr{A}=34$. Second, let $\beta$ be a curve going once around two neighbouring cusps. The word associated to $\beta$ is $L^4RL^4R$, and so the trace of the corresponding matrix $B$ is $\tr{B}=34$. 
By the above relation it follows that $\alpha$ and $\beta$ have the same length:
\[\ell(\alpha)=\ell(\beta)= 2 \arcosh\left(\frac{34}{2}\right)=4\arcosh(3).\]
The last equality is a consequence of $\arcosh(x)=\log(x+\sqrt{x^2-1})$; expressing the length as $4\arcosh(3)$ will be more convenient later.

There are many isometric copies of $\alpha$ and $\beta$. We shall call those \emph{curves of type $\alpha$} and \emph{curves of type $\beta$}, respectively.

\begin{figure}[ht]
    \centering
    \includegraphics[width=0.7\linewidth]{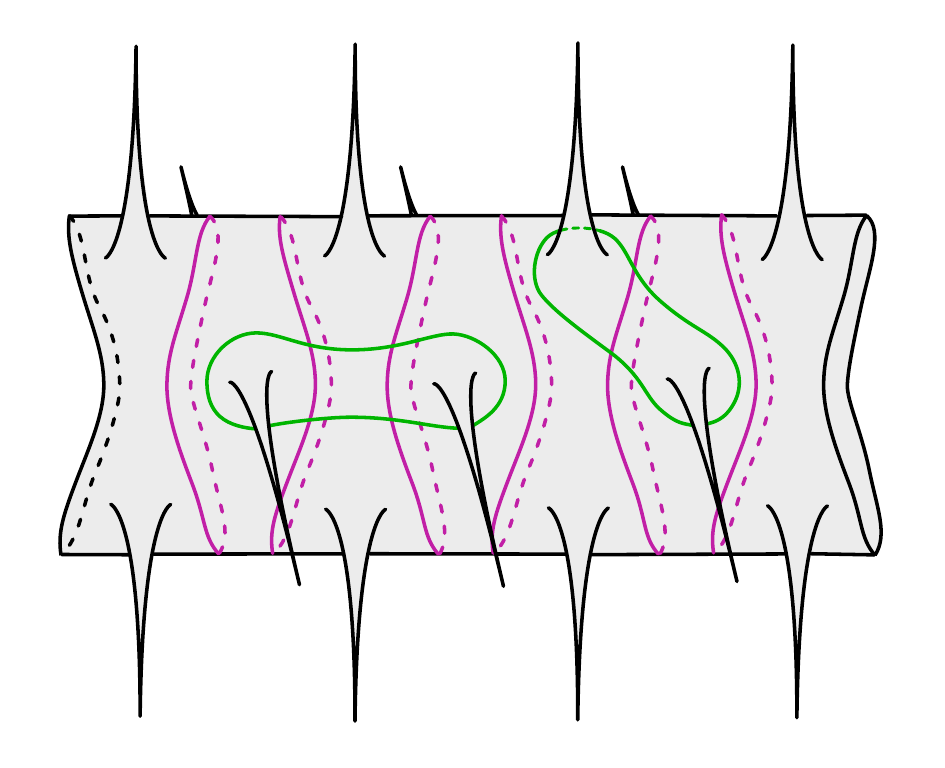}
    \caption{Hyperbolic annulus with $n$ punctures and 2 geodesic boundary components}
    \label{fig:sphere}
\end{figure}

In order to obtain the torus $T_n$ with an even number $n \geq 16$ of punctures, we simply cut $Z$ along two meridians, such that the finite annulus we obtain contains exactly $n$ punctures, see Figure~\ref{fig:sphere}. We then identify the two boundary components, both of which have the same length, to obtain an $n$-punctured torus. We want to glue the boundaries such that the tiling by ideal triangles is preserved: If $n=4m$, we glue the boundaries by identifying points horizontally, and if $n=4m+2$, we glue the boundaries with a $\frac{1}{4}$ twist.

\begin{prop}
    For even $n\geq 16$, the hyperbolic $n$-punctured torus $T_n$ constructed above satisfies:
    \begin{align*}
        \sys{T_n} &= 4\arcosh(3), \\
        \kiss{T_n} &\geq \frac{7}{2} n.
    \end{align*}
\end{prop}

\begin{proof}
    Recall that the construction of $T_n$ is slightly different for $n = 4m$ and $n=4m+2$. We assume $n=4m$, and indicate in the end, how the proof can be adjusted to work for $n=4m+2$.
    
    We know that all curves of type $\alpha$ and $\beta$ have length $4\arcosh(3)$, therefore $\sys{T_n}\leq 4\arcosh(3)$. It remains to prove that no essential curve is shorter than that. 

    For this we consider the minimal length arc $\mu$ in $X$ crossing two adjacent ideal triangles by going left (or right) in the first, and right (or left) in the second. Equivalently, $\mu$ is the unique orthogeodesic connecting opposite sides of the ideal quadrilateral given by the union of two adjacent triangles, see Figure~\ref{fig:mu}. A straightforward computation shows: $\ell(\mu)=\arcosh(3)$.

\begin{figure}[ht]
        \centering
        \includegraphics[width=0.7\linewidth]{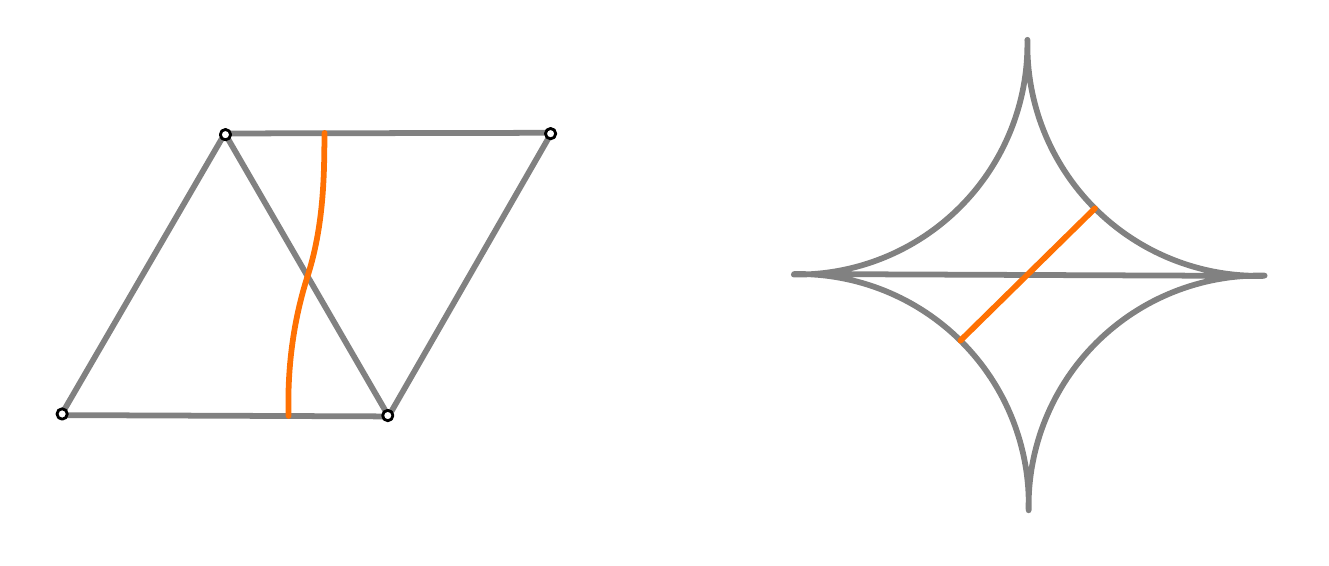}
        \caption{The orthogeodesic $\mu$ connecting opposite sides of the ideal quadrilateral viewed in $X$ (left) and in the Poincaré disk (right)}
        \label{fig:mu}
\end{figure}
    
    Let $\gamma$ be a simple closed geodesic. We prove that either $\ell(\gamma) > \sys{T_n}$ or $\ell(\gamma) \geq 4 \arcosh(3)$.
    
    Suppose $\gamma$ is non-separating. We partition $T_n$ into $\frac{n}{4}=m$ disjoint annuli consisting of 8 ideal triangles as illustrated in Figure~\ref{fig:annuli}. Each of these annuli contains a copy of $\alpha$ in its interior, denoted by $\alpha_1, \dots, \alpha_m$. We observe the following two things:
    \begin{itemize}
        \item Any simple closed geodesic intersecting $\alpha_i$ must cross the annulus containing $\alpha_i$ from one boundary component to the other.
        \item Any simple closed curve crossing one of the annuli from one boundary to the other necessarily contains a subarc connecting opposite sides of an ideal quadrilateral.
    \end{itemize}
    The first item implies that for any intersection point between $\alpha_i$ and $\gamma$, the geodesic $\gamma$ contains a subarc crossing the annulus from one boundary to the other. The second item now implies that this subarc must be longer than $\ell(\mu)=\arcosh(3)$, and therefore:
     \[ \ell(\gamma) \geq \arcosh(3) \sum_{i=1}^m |\gamma \cap \alpha_i|.\]
    We now estimate the number of intersection points between $\gamma$ and $\alpha_i$ by passing to the (topological) torus $T$ obtained from $T_n$ by filling in the punctures. Since $\gamma$ is non-separating, it is a homotopically non-trivial curve on $T$. Note that $\gamma$ and $\alpha_i$ are geodesics on $T_n$ and as such intersect minimally on $T_n$. However, this need no longer be the case on $T$. Still, the geometric intersection number $i(\gamma, \alpha_i)$ on $T$ serves as a lower bound for the number of intersection points on $T_n$:
        \[ |\gamma \cap \alpha_i| \geq i(\gamma, \alpha_i).\]
    The curves $\alpha_1, \dots, \alpha_m$ are all homotopic on $T$, so $i(\gamma, \alpha_1)= \dots =i(\gamma, \alpha_m)$. Combined with the above considerations, this yields:
    \[ \ell(\gamma) \geq \arcosh(3) i(\gamma, \alpha_1) m.\]
    If $i(\gamma, \alpha_1) \geq 1$, this implies 
    \[\ell(\gamma)\geq m \arcosh(3) \geq 4 \arcosh(3),\]
    since $n=4m \geq 16$. If $i(\gamma, \alpha_1) = 0$, then $\gamma$ is homotopic to the curves $\alpha_1, \dots, \alpha_m$ on $T$. By considering the four horizontal annuli and their core geodesics $\eta_1, \dots, \eta_4$, as illustrated in Figure~\ref{fig:annuli}, we conclude in the same way:
    \begin{align*}
        \ell(\gamma) &\geq \arcosh(3) \sum_{i=1}^4 |\gamma \cap \eta_i| \\
        &\geq \arcosh(3) \sum_{i=1}^4 i(\gamma, \eta_i) \\
        &= 4\arcosh(3),
    \end{align*}
    where the last equality holds since $i(\gamma, \eta_i)=i(\alpha, \eta_i)=1$.

\begin{figure}[ht]
    \centering
    \includegraphics[width=0.45\linewidth]{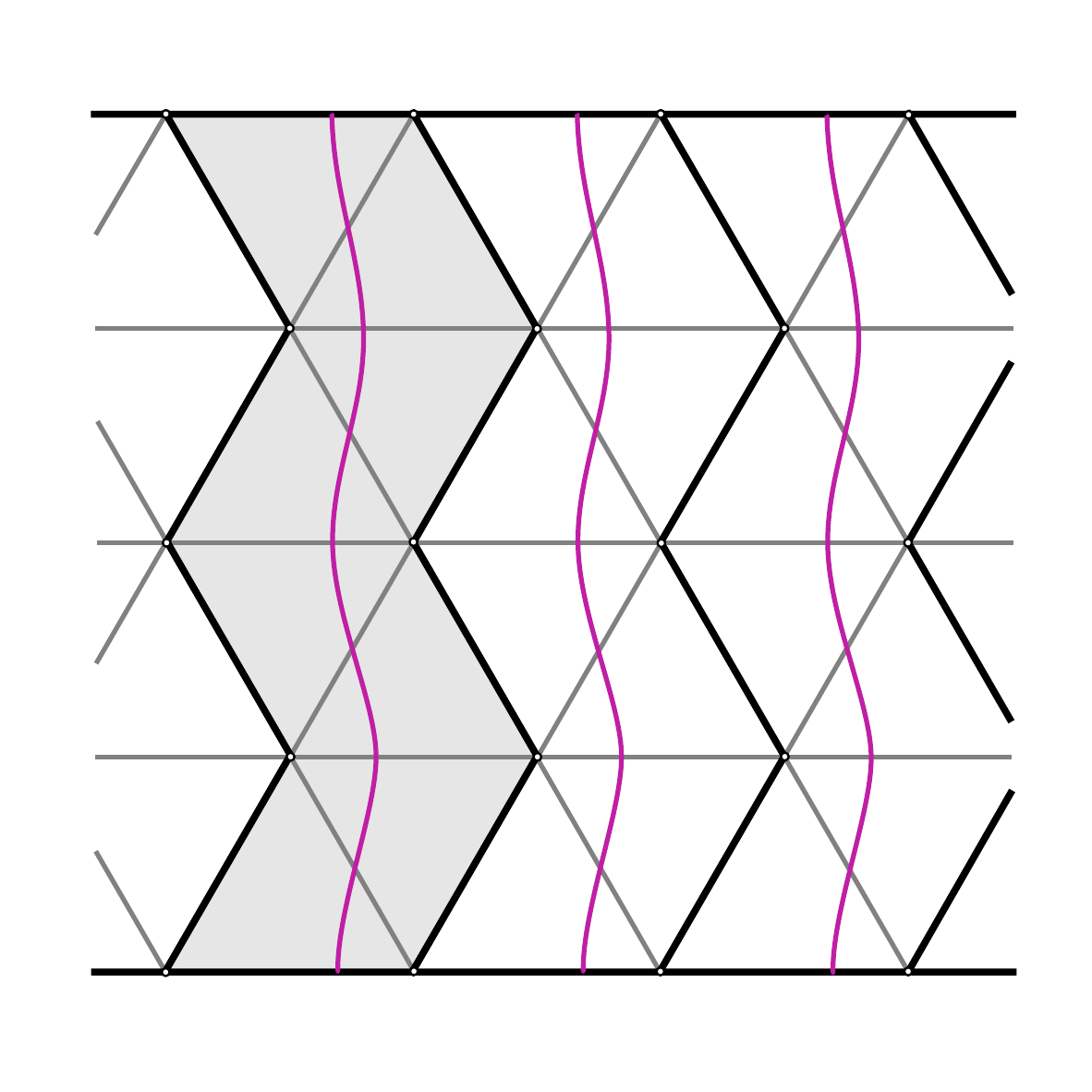}
    \includegraphics[width=0.45\linewidth]{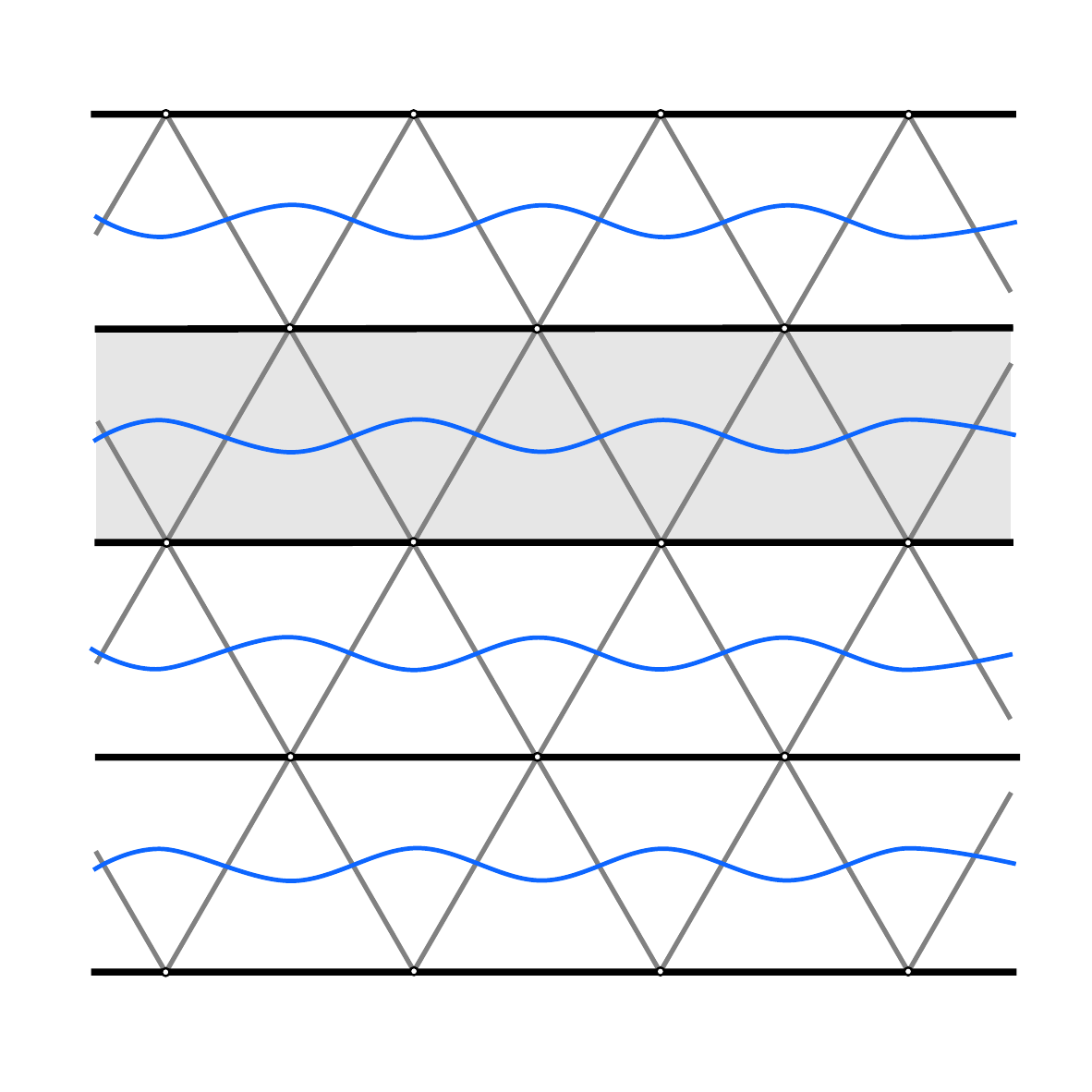}
    \caption{Left: $T_n$ partitioned into $\frac{n}{4}$ vertical annuli containing curves $\alpha_i$ (purple). Right: 4 horizontal annuli containing curves $\eta_i$ (blue).}
    \label{fig:annuli}
\end{figure}

    If $n=4m+2$, the argument works analogously, except that the 4 geodesics $\eta_1, \dots, \eta_4$ get identified to one geodesic $\eta$ winding around the torus four times, as the cylinder is glued with a $\frac{1}{4}$ twist. Since $i(\alpha, \eta)=4$, the same estimates can be concluded.
    
    Now suppose $\gamma$ is separating. Since $\gamma$ is essential, this means it bounds a disk containing at least 2 cusps and lifts to a simple closed geodesic $\tilde \gamma$ on $X$. There must be at least one arc $\tilde \mu$ of $\tilde \gamma$ that connects opposite sides of an ideal quadrilateral, since otherwise $\gamma$ would be homotopic to a puncture. We define the isometry $R:X\to X$, as the reflection on the line extending the side of the triangle in the interior of the ideal quadrilateral containing $\tilde \mu$, see Figure~\ref{fig:isometry}. The curve $R(\tilde \gamma)$ projects to a closed geodesic $\delta$ on $T_n$. Since $R$ is an isometry, $\ell(\gamma) = \ell(\delta)$. By construction, the arcs $\tilde \mu$ and $R(\tilde\mu)$ intersect once, see Figure~\ref{fig:isometry}. Therefore, since $\tilde\gamma$ is separating, $\tilde \gamma$ and $R(\tilde \gamma)$ intersect at least twice and thus, so do $\gamma$ and $\delta$. Due to the intersection properties \eqref{in} and \eqref{cu} of systoles, it follows that either $\gamma$ is not a systole (and therefore $\ell(\gamma) > \sys{T_n}$), or that $\gamma$ bounds exactly 2 cusps.
    
\begin{figure}[ht]
        \centering
        \includegraphics[width=0.45\linewidth]{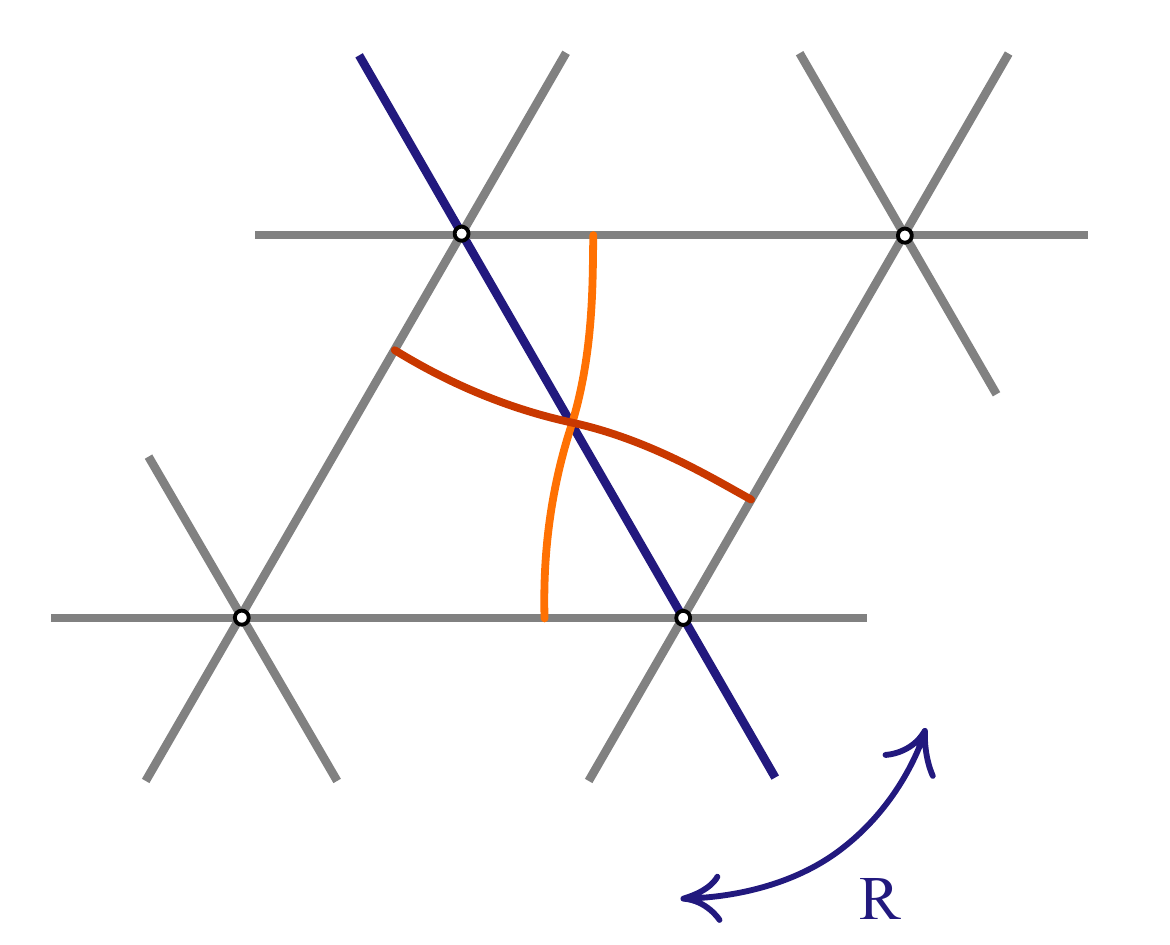}
        \caption{The isometry $R$, the arc $\tilde \mu$ and its image under $R$}
        \label{fig:isometry}
\end{figure}
    
    If $\gamma$ bounds two cusps that are connected by an edge of a triangle, then $\gamma$ is a curve of type $\beta$, so $\ell(\gamma)= 4 \arcosh(3)$. If not, then observe that $\gamma$ must contain two disjoint subarcs corresponding to subwords $LR^5L$ (or $RL^5R$), as depicted in Figure~\ref{fig:separating}. Each of those arcs in turn contains two arcs connecting opposite sides of ideal quadrilaterals, making it longer than $4\arcosh(3)$.

    \begin{figure}[ht]
        \centering
        \includegraphics[width=0.45\linewidth]{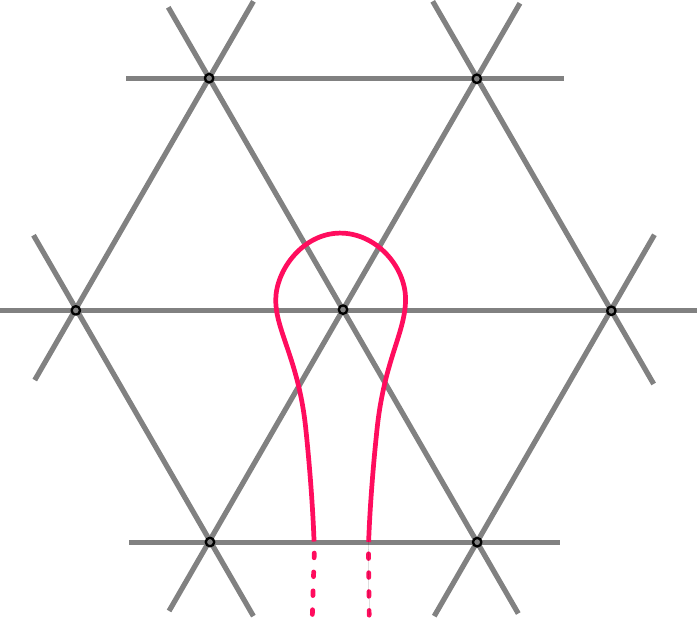}
        \caption{An arc of a curve bounding two cusps}
        \label{fig:separating}
    \end{figure}
    
    This establishes that $\sys{T_n}=4 \arcosh(3)$. By the computations at the beginning of this section, we know that $T_n$ has many curves of length $4\arcosh(3)$, we now know that these are systoles. Around each cusp, there are six curves of type $\beta$, after accounting for double counting we see that there are precisely $3n$ of them. For the curves of type $\alpha$, we see that there is one per two cusps, so $\frac{n}{2}$ of them. In total, there are at least $\frac{7}{2}n$ systoles.
\end{proof}

\section{Variable curvature}\label{section:variable}

In this section, we prove Theorem~\ref{thm:rkiss} and compare the kissing number of hyperbolic tori to those equipped with a complete, finite area Riemannian metric of variable curvature.

As already mentioned in the introduction, homotopy classes of curves may now contain several, possibly infinitely many, geodesics. From now on, we thus count homotopy classes of systoles, rather than systoles themselves. It is a useful property that systoles are shortest geodesics in their homotopy class. As such, they enjoy similar intersection properties as hyperbolic geodesics: Any two of them intersect minimally \cite[Theorem 3.3 and Section 4]{freedman1982}.

\subsection{Upper bound}

We begin by pointing out that the intersection properties \eqref{in} and \eqref{cu} stated in Section~\ref{section:upper} still hold in the variable curvature setting. Indeed, the proof given in \cite{Fanoni_2015} is a consequence of the fact that systoles intersect minimally and that smoothing intersection points reduces length. This is also true for Riemannian surfaces with variable curvature and therefore so are \eqref{in} and \eqref{cu}. As in the hyperbolic setting, we are therefore able to consider the sets $A(T_n)$ and $\Sys{T_n} \setminus A(T_n)$, and know, as before, $|A(T_n)/\sim| \leq 3n$. Again, $\Sys{T_n} \setminus A(T_n)$ is a 1-system and therefore $|(\Sys{T_n} \setminus A(T_n)) / \sim| \leq 3n$ by \cite[Theorem 1.2]{Malestein_2013}, implying the upper bound of Theorem~\ref{thm:rkiss}. We remark that this bound holds for all $n\in \N$.

\subsection{Lower bound}

For the lower bound, we describe a construction of a Riemannian metric on an $n$-punctured torus with $4n$ systoles, for $n\geq 7$. This is essentially a version of the $n$-punctured sphere given in \cite{baader2025}, where instead of capping off a cylinder to obtain a sphere, we glue the boundary components to obtain a torus. We briefly recall the key points of the construction, for more details see \cite{baader2025}. As in the previous section, we consider a tiling of $\R^2$ by euclidean equilateral triangles, or equivalently the hexagonal lattice spanned by vectors $e_1$ and $\frac{1}{2}e_1 + \frac{\sqrt{3}}{2}e_2$. At each lattice point we remove a disk of radius $r$, which we will specify later, and glue in cusps, resulting in a plane $X$ with countably many cusps. The quotient by the isometry induced by the translation by $\frac{1}{2}e_1+\frac{3\sqrt{3}}{2}e_2$ yields an infinite cylinder $Z$. This corresponds to taking three rows of triangles and identifying the boundaries with a horizontal shift by $\frac{1}{2}$. By varying the radius $r$, it can be arranged that the meridians and the curves bounding two neighbouring cusps have the same length. The torus is now obtained like before: we cut the cylinder along two suitable meridians, get a finite annulus with $n$ punctures and two geodesic boundaries of equal length and glue the boundaries in such a way that the tiling by triangles is preserved. Outside a neighbourhood of the punctures the metric is Euclidean, it is therefore easy to see that the meridians, and thus the curves bounding two neighbouring cusps are systoles. Carefully counting the (isotopy classes of) meridians shows that there are $n$ of them. Indeed, they form a pair of pants decomposition of the $n$-punctured torus. Furthermore, there are $3n$ systoles bounding pairs of neighbouring cusps. In total, we thus have at least $4n$ systoles, yielding the lower bound in Theorem~\ref{thm:rkiss}.

\subsection{The torus with 7 punctures}

\begin{figure}
    \centering
    \includegraphics[width=0.5\linewidth]{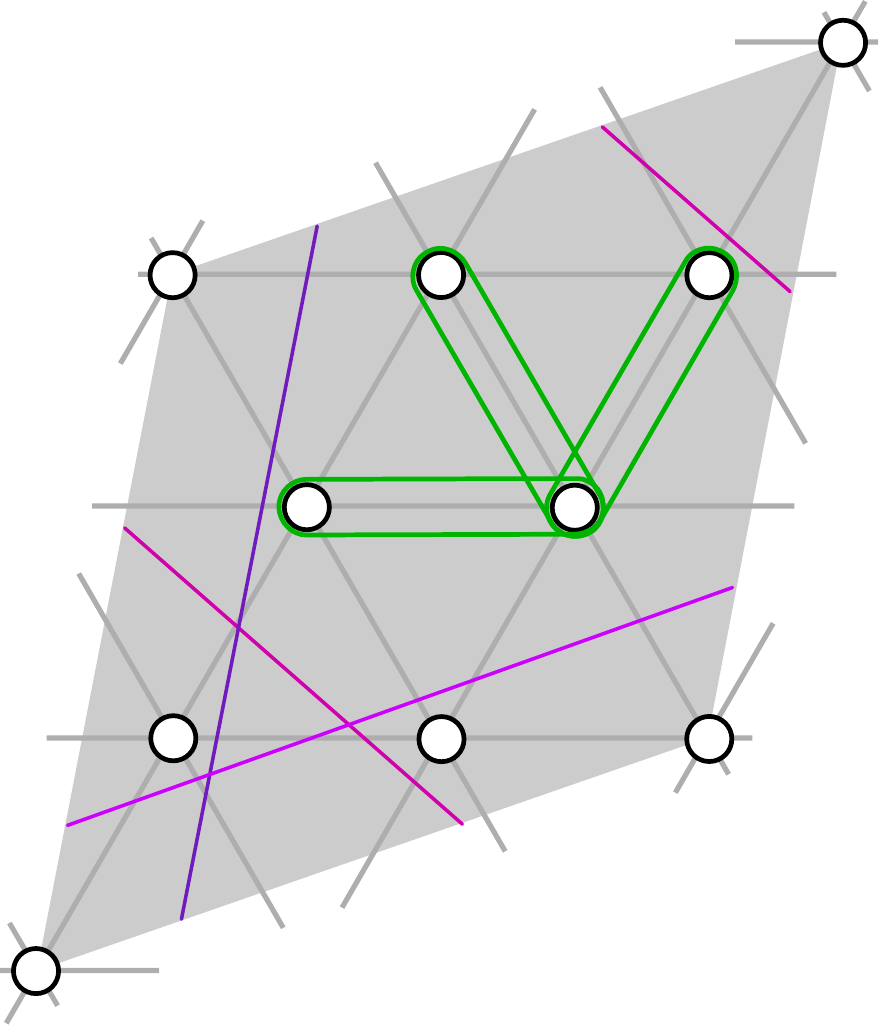}
    \caption{A torus with 7 punctures and 42 systoles}
    \label{fig:t7}
\end{figure}

We now consider the special case of $n=7$. As mentioned above, the upper bound $6n$ holds for any $n$, and therefore $\max\{\kiss{T} \mid T\in\mathcal{RM}_{1,7}\} \leq 42$. Let $T_7$ be the torus obtained from taking a parallelogram in the punctured plane $X$ as in Figure~\ref{fig:t7} and identifying opposite sides. This corresponds to the construction described above if the boundaries of the annulus are glued in the correct way. Due to symmetry, there are now two additional isometric copies of the meridians, each rotated by $\frac{\pi}{3}$ (purple in Figure~\ref{fig:t7}). All of these 21 curves are systoles. Together with the 21 curves bounding neighbouring cusps (green in Figure~\ref{fig:t7}), we get $\kiss{T_7}=42$.

We point out that $T_7$ maximises both $|A(T)|$ and $|\Sys{T}\setminus A(T)|$. In particular, the 21 meridians contained in $\Sys{T_7}\setminus A(T_7)$ form a maximal 1-system on the 7-punctured torus. 

\section{Final remarks}

Surfaces obtained by glueing ideal triangles without shear appear in several sources, such as \cite{Fanoni_2015, Petri_2017, schmutz1994congruence}. In \cite{Fanoni_2015} they are used to show that for every genus, there exists a hyperbolic metric such that there are systoles that intersect twice. In \cite{Petri_2017} glueing ideal triangles is used to construct random surfaces. In both, curves are expressed as words in $L$ and $R$ and a more algebraic approach is used to analyse the systoles.
    
The congruence surfaces $C(N)$ corresponding to congruence subgroups $\Gamma(N)$ of $PSL(2, \Z)$ can also be obtained by glueing triangles without shear, see \cite{schmutz1994congruence}. In particular, $C(6)$ can be obtained from the punctured plane $X$, constructed in Section~\ref{section:lower}, by taking a regular hexagon consisting of four rows of triangles and identifying opposite sides. The resulting surface is a torus with 12 punctures. The curves of type $\alpha$ and $\beta$ are systoles, there are 18 and 36 of them, respectively, resulting in $\kiss{C(6)}=54= \frac{9}{2}n$. The large kissing number comes from the fact that in $C(6)$ there are three versions of the curves of type $\alpha$, rotated by $\pi/3$, all of which are systoles. 
Even this very symmetric 12-punctured torus $C(6)$ does not realise the upper bound $6n$ (which for $n\leq 59$ is better than the bound $4n+118$ of Theorem~\ref{thm:kiss}). Indeed, the subset of systoles $A(C(6))$ do not form a maximal 1-system. Instead of three sets of 12 parallel systoles decomposing the torus into pairs of pants, there are three sets containing only six parallel systoles, each separated by two cusps. It is the same phenomenon for the $n$-punctured tori $T_n$ constructed in Section~\ref{section:lower}: the meridians do not form a pants decomposition, instead there are always 2 cusps between two of them. However, $C(6)$ and $T_n$ do maximise $|A(T)|$. It seems plausible that this hints that $|A(T)|$ and $|\Sys{T}\setminus A(T)|$ cannot be maximised simultaneously and that the existence of many systoles of one type prevents the existence of many systoles of the other type.

The $n$-punctured Riemannian tori constructed in Section~\ref{section:variable} provide examples of greater kissing number than their hyperbolic counterpart of Section~\ref{section:lower}. In the case of $n$-punctured spheres, we know that for ${n\geq13}$ the maximal kissing number in the Riemannian setting is strictly greater than in the hyperbolic setting \cite{baader2025}. It seems plausible that the same holds for $n$-punctured tori. Of course there is a small overlap of the bounds in Theorem~\ref{thm:kiss} and the ones in Theorem~\ref{thm:rkiss}, so this needs yet to be proved. 

\subsection*{AI disclosure statement}

No AI was used at any step of preparing this article. 


 \bibliographystyle{acm}
 \bibliography{bibliography}

@article{baader2025,
    title={Systoles on punctured spheres}, 
    author={Sebastian Baader and Jasmin Jörg},
    year={2025},
    journal={Geometriae Dedicata},
    volume={219},
    number={75},
    issue={5},
    doi= {https://doi.org/10.1007/s10711-025-01035-0}
}

@article{Brooks2004,
 author = {Brooks, Robert and Makover, Eran},
 title = {Random construction of {Riemann} surfaces},
 fjournal = {Journal of Differential Geometry},
 journal = {J. Differ. Geom.},
 issn = {0022-040X},
 volume = {68},
 number = {1},
 pages = {121--157},
 year = {2004},
 language = {English},
 doi = {10.4310/jdg/1102536712},
 zbMATH = {5033782},
 Zbl = {1095.30037}
}

@book{buser1992,
  title={Geometry and Spectra of Compact Riemann Surfaces},
  author={Peter Buser},
  year={1992},
    publisher={Birkhäuser Boston, MA}  
}

@article{Fanoni_2015,
   title={Systoles and kissing numbers of finite area hyperbolic surfaces},
   volume={15},
   ISSN={1472-2747},
   url={http://dx.doi.org/10.2140/agt.2015.15.3409},
   DOI={10.2140/agt.2015.15.3409},
   number={6},
   journal={Algebraic \& Geometric Topology},
   publisher={Mathematical Sciences Publishers},
   author={Fanoni, Federica and Parlier, Hugo},
   year={2015},
   month=dec, pages={3409–3433} }

@article{freedman1982,
 author = {Freedman, Michael and Hass, Joel and Scott, Peter},
 title = {Closed geodesics on surfaces},
 fjournal = {Bulletin of the London Mathematical Society},
 journal = {Bull. Lond. Math. Soc.},
 issn = {0024-6093},
 volume = {14},
 pages = {385--391},
 year = {1982},
 language = {English},
 doi = {10.1112/blms/14.5.385},
}

@article{Malestein_2013,
   title={Topological designs},
   volume={168},
   ISSN={1572-9168},
   url={http://dx.doi.org/10.1007/s10711-012-9827-9},
   DOI={10.1007/s10711-012-9827-9},
   number={1},
   journal={Geometriae Dedicata},
   publisher={Springer Science and Business Media LLC},
   author={Malestein, Justin and Rivin, Igor and Theran, Louis},
   year={2013},
   month=feb, pages={221–233} 
}

@article{Petri_2017,
   title={Random regular graphs and the systole of a random surface},
   volume={10},
   ISSN={1753-8416},
   url={http://dx.doi.org/10.1112/topo.12005},
   DOI={10.1112/topo.12005},
   number={1},
   journal={Journal of Topology},
   publisher={Wiley},
   author={Petri, Bram},
   year={2017},
   month=jan, pages={211–267} }

@article{schmutz1994systoles,
  title={Systoles on {R}iemann surfaces},
  author={Schmutz, Paul},
  journal={Manuscripta Mathematica},
  volume={85},
  number={1},
  pages={429--447},
  year={1994},
  publisher={Springer}
}

@article{schmutz1994congruence,
  title={Congruence subgroups and maximal {R}iemann surfaces},
  author={Schmutz, Paul},
  journal={The Journal of Geometric Analysis},
  volume={4},
  number={2},
  pages={207--218},
  year={1994},
}

@article{schaller1997extremal,
  title={Extremal {R}iemann surfaces with a large number of systoles},
  author={Schmutz-Schaller, Paul},
  journal={Contemporary Mathematics},
  volume={201},
  pages={9--20},
  year={1997}
}
\end{document}